\documentclass[11pt]{amsart}
\usepackage[margin=1.12in]{geometry}
\usepackage{amsmath,amssymb,amsthm,mathtools,booktabs,array,microtype,longtable}
\usepackage[hidelinks]{hyperref}

\newtheorem{theorem}{Theorem}[section]
\newtheorem{lemma}[theorem]{Lemma}
\newtheorem{proposition}[theorem]{Proposition}

\theoremstyle{remark}

\numberwithin{equation}{section}
\newcommand{\HH}{\mathbb H}
\newcommand{\tr}{\operatorname{tr}}
\title[Minimal hypersurfaces in $H^5(-1)$]{Complete minimal hypersurfaces  in $H^5(-1)$}
\author [Q. -M. Cheng, F. Li  and G. Wei]{Qing-Ming Cheng, Fengjiang Li{$^+$}  and Guoxin Wei{$^+$}}
\address{Qing-Ming Cheng \newline
\indent
Mathematical Science Research Center, \newline 
\indent Chongqing University of Technology, Chongqing 400054, P. R. China. 
\vskip 1mm
\indent
Osaka Central Advanced Mathematical Institute \newline
\indent
Osaka Metropolitan University, Osaka 558-8585, Japan. \newline
\indent qingmingcheng@yahoo.com, chengqingming@cqut.edu.cn }
\address{Fengjiang Li \newline
\indent
Mathematical Science Research Center, \newline 
\indent Chongqing University of Technology, Chongqing 400054, P. R. China. \newline 
\indent fengjiangli@cqut.edu.cn }

\address{Guoxin Wei \newline
\indent   School of Mathematical Sciences, \newline 
\indent  South China Normal University, Guangzhou 510631, P. R. China. \newline 
\indent weiguoxin@tsinghua.org.cn}

\thanks{$+$ Fengjiang Li  and Guoxin Wei are corresponding authors}
\thanks{*This work was supported by  National Natural Science Foundation of China (Grant Nos.
12301062, 12571050, 12671065), Natural Science Foundation of Chongqing
(No.CSTB2024NSCQ-MSX0537), Japan Society for the Promotion of Science Grant-in-Aid
for Scientific Research (C) (Grant No. 25K06992).}
\date{}


\begin{document}
\begin{abstract}
For  a 4-dimensional complete minimal hypersurface $X:M^4\to H^5(-1)$ with
constant scalar curvature in the hyperbolic space $H^5(-1)$,  in this paper, we prove that $X:M^4\to H^5(-1)$
is totally geodesic if $f_3$ is constant.
We apply the generalized maximum principle to both extremal values
of the fourth power sum.
Interpolation identities and covariant-derivative equations exclude
the possible limiting spectra.
In particular, the Gauss--Kronecker curvature vanishes identically.
\end{abstract}

\maketitle

\section{Introduction}
For  an $n$-dimensional complete minimal hypersurface $X:M^n\to H^{n+1}(-1)$ with
constant scalar curvature in the hyperbolic space $H^{n+1}(-1)$,
we denote the shape operator and the second fundamental form by
$\mathbf A$ and $\vec h$, respectively.
Put $S=|\vec h|^2$ and $f_k=\operatorname{tr}(\mathbf A^k)$.
The Gauss equation yields that the scalar curvature is constant if and only if $S$ is constant.
In this paper, hypersurfaces are connected and immersed unless otherwise stated.

The classification of minimal hypersurfaces with constant scalar
curvature is closely related to the Chern problems  in the unit sphere.
Simons~\cite{Simons} proved the first pinching theorem.
Chern, do Carmo and Kobayashi~\cite{CDK} and Lawson~\cite{Lawson}
classified its equality case.
Peng--Terng~\cite{PT1,PT2} and 
Yang--Cheng~\cite{YC91, YC94,YC98} and so on gave  second  gap estimates.

Under the additional assumption that $f_3$ is constant,
Cheng--Wei--Yamashiro~\cite{CWY25} improved the second-gap estimate
for complete minimal hypersurfaces of dimension at least five
in the unit sphere.
Recently, Cheng--Li--Wei--Yin~\cite{CLWY} proved that $S>3n/2$
if $S>n$ for complete minimal hypersurfaces of dimension $n\ge4$
with constant scalar curvature.

In Euclidean space, Cheng--Wan~\cite{CW} classified complete
three-dimensional hypersurfaces with constant mean curvature and
constant scalar curvature. Their minimal case is a hyperplane.
In hyperbolic space,  it is well-known that one proposes the following:
\vskip2mm
\noindent
{\bf  Conjecture}.
A complete minimal hypersurface with constant scalar curvature in
the hyperbolic space $H^{n+1}(-1)$ is isometric to the hyperbolic
space $H^n(-1)$.
\vskip2mm
Recently, Cheng--Li--Wei~\cite{CLW} have proven that a 
 three-dimensional complete minimal  hypersurface $H^4(-1)$ with constant 
 scalar curvature is isometric to the hyperbolic space  $H^3(-1)$, that is,
 the above conjecture is conformed for $n=3$.

For dimension four, Cui--Zhang~\cite{CZ} have proved that 
complete minimal hypersurfaces in $H^5(-1)$ with constant
scalar curvature and zero Gauss--Kronecker curvature is totally geodesic.
Chen--Li~\cite{ChenLi25} proved local rigidity for hypersurfaces
with constant mean and scalar curvatures and at most three distinct
principal curvatures in dimension at least four.

Our main purpose in this paper is to classify complete minimal
hypersurfaces in $H^5(-1)$ with constant scalar curvature and
constant $f_3$. We obtain the following.

\begin{theorem}\label{thm:four}
Let $X:M^4\to H^5(-1)$ be a complete minimal hypersurface with
constant scalar curvature. If $f_3$ is constant, then $X:M^4\to H^5(-1)$ is
totally geodesic. Moreover, the immersion parametrizes a totally
geodesic $H^4(-1)$.
\end{theorem}

The theorem does not assume that the Gauss--Kronecker curvature
vanishes.
The generalized maximum principle of Omori~\cite{Omori}
and  Yau~\cite{Yau} plays an important role in order to our theorem.
Interpolation identities exclude limits with four distinct
principal curvatures. The remaining limits force $f_3=0$ and include a spectrum with
two double principal curvatures.
Third covariant derivatives of $f_3$ exclude this last case.

In Section~\ref{sec:prelim}, we give the notation and basic formulas
in the conventions of Cheng--Peng~\cite{CP}.
Sections~\ref{sec:simple} and~\ref{sec:outside} exclude two kinds
of limiting spectra.
In Section~\ref{sec:endpoints}, we determine the extremal
Gauss--Kronecker values.
Section~\ref{sec:twodouble} treats the limit with two double roots.
The last section gives a proof of Theorem~\ref{thm:four}.

\section{Notation and lemmas}\label{sec:prelim}
All hypersurfaces are smooth, connected and immersed.
When necessary, pass to a connected normal orientation cover, with
its complete induced metric, and fix its unit normal.
Every index in the proof ranges from $1$ to $4$.
Write
\[
 \vec h=\sum_{i,j}h_{ij}\omega_i\otimes\omega_j,\qquad
 S=\sum_{i,j}h_{ij}^2,\qquad
 f_r=\tr(\mathbf A^r),\qquad K=\det\mathbf A.
\]
We choose a principal orthonormal frame at the point under consideration:
$h_{ij}=\lambda_i\delta_{ij}$.
The principal curvatures are ordered as
$\lambda_1\le\lambda_2\le\cdots\le\lambda_n$.
Minimality gives $\sum_i\lambda_i=0$.
The Gauss equation gives $R=-n(n-1)-S$, so $S$ is constant.
Our derivative notation is
\[
 h_{ijk}=\nabla_kh_{ij},\qquad h_{ijkl}=\nabla_l\nabla_kh_{ij}.
\]
The curvature conventions agree with Cheng--Peng~\cite{CP}:
\begin{align*}
 R_{ijkl}&=-(\delta_{ik}\delta_{jl}-\delta_{il}\delta_{jk})
                   +h_{ik}h_{jl}-h_{il}h_{jk},\\
 h_{ijk}&=h_{ikj},\\
 h_{ijkl}-h_{ijlk}
   &=\sum_p(h_{ip}R_{pjkl}+h_{pj}R_{pikl}).
\end{align*}
In particular, $h_{ijk}$ is fully symmetric.
We quote the Simons equation in these conventions:
\begin{equation}\label{eq:basic}
 \Delta h_{ij}=-(S+n)h_{ij}.
\end{equation}
At a point diagonalizing $\mathbf A$.
Define
\[
 A=\sum_{i,j,k}\lambda_i^2h_{ijk}^2,\qquad
 B=\sum_{i,j,k}\lambda_i\lambda_jh_{ijk}^2,\qquad
 C=\sum_{i,j,k}\lambda_i h_{ijk}^2.
\]
For $n=4$, if $S$ and $f_3$ are constant
the standard identities in~\cite[Section 2]{CP} specialize to
\begin{align}
 \sum_{i,j,k} h_{ijk}^2&=S(S+4),\label{four:eq:norm}\\
 2C&=(S+4)f_3,\label{four:eq:cubic}\\
 \dfrac14\Delta f_4&=-(S+4)f_4+2A+B,\\
\sum_{i,j,k,l} h_{ijkl}^2&=S(S+4)(S+11)+3(A-2B).
 \label{four:eq:second}
\end{align}
We use these quoted formulas without repeating their derivations.
Constancy of both $S$ and $f_3$ also gives
\begin{equation}
 A-2B=Sf_4-f_3^2+S^2.\label{four:eq:ab}
\end{equation}
For clarity, this last identity follows directly from
\[
 \sum_i\lambda_i h_{iikk}=-\sum_{ij}h_{ijk}^2,
 \qquad
 \sum_i\lambda_i^2h_{iikk}=-2\sum_{ij}\lambda_i h_{ijk}^2,
\]
and
$h_{iikk}-h_{kkii}=(\lambda_i-\lambda_k)(-1+\lambda_i\lambda_k)$.
Indeed, the contraction of their difference is
\[
 A-2B
 =\sum_{ik}\lambda_i^2\lambda_k(\lambda_i-\lambda_k)
   (-1+\lambda_i\lambda_k)=S^2+Sf_4-f_3^2.
\]

\begin{lemma}[Omori~\cite{Omori}]\label{lem:omori}
Let $M$ be complete with sectional curvature bounded from below.
If $u\in C^2(M)$ is bounded above, there is a sequence $p_m\in M$ such that
\[
 u(p_m)\longrightarrow\sup_Mu,\qquad
 |\nabla u|(p_m)\longrightarrow0,\qquad
 \nabla^2u(p_m)\le\frac1m g(p_m).
\]
\end{lemma}
For constant $S$, the Gauss equation gives a uniform lower bound for
sectional curvature. Moreover, every fixed power sum $f_r$ is bounded.
Thus Lemma~\ref{lem:omori} applies to both extremal values of $f_4$.

\begin{lemma}[Cartan~\cite{Cartan}]\label{lem:cartan}
A minimal hypersurface in $H^{n+1}(-1)$ with locally constant principal
curvatures is totally geodesic.
\end{lemma}

The Gauss equation bounds sectional curvature from below, and $f_4$ is bounded.
For either $\sup f_4$ or $\inf f_4$, the Hessian generalized maximum principle
therefore supplies diagonalized tensor limits through third order, with
$\nabla f_4=0$ and the corresponding limiting Hessian inequality.
All calculations below refer to these limits.

\section{Simple limiting spectra}\label{sec:simple}

\begin{proposition}\label{four:lem:simple}
Assume $S>0$. A Hessian Omori sequence for either $\sup f_4$ or $\inf f_4$
cannot have four distinct limiting principal curvatures.
\end{proposition}
\begin{proof}
Suppose, for contradiction, that $\lambda_1<\lambda_2<\lambda_3<\lambda_4$
at the limit. Since $\sum_ih_{ii}=0$, $S$ and  $f_3$ are constnat and using $\nabla f_4\to0$ gives
\[
 \sum_i\lambda_i^r h_{iik}=0\quad(r=0,1,2,3),
 \qquad\text{hence}\quad h_{iik}=0.
\]
Thus only the components with three distinct indices survive. Set
\[
 x_\ell=h_{ijk}^2\quad\text{when }\{i,j,k,\ell\}=\{1,2,3,4\},
 \qquad q_r=\sum_{\ell=1}^4\lambda_\ell^r x_\ell.
\]
Equations \eqref{four:eq:norm}--\eqref{four:eq:ab} yield
\begin{align}
 6q_0&=\sum_{i\neq j\neq k\neq i}h_{ijk}^2=S(S+4),\\
 4q_1=&\sum_{\{i, j, k,l\}=\{1,2,3,4\}}\lambda_lh_{ijk}^2 =-(S+4)f_3,\\
 q_2&=\frac{4Sq_0-Sf_4+f_3^2-S^2}{6}.
 \label{four:eq:moments}
\end{align}
Indeed, each unordered triple occurs six times in $|\nabla h|^2$.
Its contributions to $A,B,C$ are obtained by summing over its permutations.
Since $\sum_i\lambda_i=0$, these give
\[
 |\nabla h|^2=6q_0,\qquad
 A=2Sq_0-2q_2,\qquad B=2q_2-Sq_0,\qquad C=-2q_1.
\]
Thus $A-2B=4Sq_0-6q_2$, and
\eqref{four:eq:norm}, \eqref{four:eq:cubic}, \eqref{four:eq:ab} give
\eqref{four:eq:moments}.

Let
\[
 p(t)=\prod_i(t-\lambda_i)
 =t^4-\frac S2t^2-\frac{f_3}{3}t+K,
 \qquad p_i'=p'(\lambda_i).
\]
For fixed $k$, the limiting eigenvalue Hessians satisfy
\[
 \lambda_{i;kk}=h_{iikk}
       +2\sum_{j\ne i}\frac{h_{ijk}^2}{\lambda_i-\lambda_j}.
\]
At the limit $\lambda_{i;k}=h_{iik}=0$. Hence the second derivatives of
the first three constant power sums reduce to
\[
 0=(f_r)_{;kk}
   =r\sum_i\lambda_i^{r-1}\lambda_{i;kk},\qquad r=1,2,3.
\]
It follows that the vector
$(\lambda_{1;kk},\ldots,\lambda_{4;kk})$ lies in the kernel of the
three-row Vandermonde matrix. Since
\[
 \sum_i\frac{\lambda_i^r}{p_i'}=0\ (r=0,1,2),
 \qquad \sum_i\frac{\lambda_i^3}{p_i'}=1,
\]
there are real numbers $L_k$ such that
\begin{equation}
 \lambda_{i;kk}=\frac{L_k}{p_i'},\qquad
 (f_4)_{;kk}=4L_k,\qquad
 L_k\le0\text{ at the upper limit},\quad
 L_k\ge0\text{ at the lower limit}.
 \label{four:eq:L}
\end{equation}
All these statements concern limits; no differentiation of a pointwise
critical-point assumption is used.

\smallskip\noindent\emph{Ricci commutation.}
For $i\ne k$, Ricci commutation and \eqref{four:eq:L} give
\begin{equation}
 \frac{L_k}{p_i'}-\frac{L_i}{p_k'}
 +2(\lambda_i-\lambda_k)
 \sum_{j\notin\{i,k\}}
 \frac{x_\ell}{(\lambda_i-\lambda_j)(\lambda_k-\lambda_j)}
 =(\lambda_i-\lambda_k)(-1+\lambda_i\lambda_k),
 \label{four:eq:ricci}
\end{equation}
where $\ell$ is the index complementary to $i,j,k$.
If $\{j,\ell\}$ complements $\{i,k\}$, put
\[
 D_{ik}=(\lambda_i-\lambda_j)(\lambda_k-\lambda_j)
         (\lambda_i-\lambda_\ell)(\lambda_k-\lambda_\ell).
\]
An elementary interpolation identity is
\begin{equation}
 \sum_{j\notin\{i,k\}}
 \frac{x_\ell}{(\lambda_i-\lambda_j)(\lambda_k-\lambda_j)}
 =\frac{q_0\lambda_i\lambda_k-q_1(\lambda_i+\lambda_k)+q_2}{D_{ik}}.
 \label{four:eq:interpolation}
\end{equation}
To verify this, multiply the left side by $D_{ik}$.
For the two complementary indices $j,\ell$, the result is
\begin{align*}
 &x_\ell(\lambda_\ell-\lambda_i)(\lambda_\ell-\lambda_k)
   +x_j(\lambda_j-\lambda_i)(\lambda_j-\lambda_k)\\
 &\quad=\sum_{r=1}^4 x_r(\lambda_r-\lambda_i)(\lambda_r-\lambda_k)\\
 &\quad=q_2-(\lambda_i+\lambda_k)q_1+\lambda_i\lambda_kq_0.
\end{align*}
The terms $r=i,k$ vanish. This proves \eqref{four:eq:interpolation}.
Since $p_i'p_k'=-(\lambda_i-\lambda_k)^2D_{ik}$,
\eqref{four:eq:ricci} becomes
\begin{align}
 p_k'L_k-p_i'L_i&=(\lambda_i-\lambda_k)^3 E_{ik},\label{four:eq:difference}\\
 E_{ik}&=-D_{ik}(-1+\lambda_i\lambda_k)
       +2\{q_0\lambda_i\lambda_k-q_1(\lambda_i+\lambda_k)+q_2\}.
\end{align}

Take $i=2,k=3$. Parametrize the ordered spectrum by
\[
 (\lambda_1,\lambda_2,\lambda_3,\lambda_4)
 =(-m-a,m-b,m+b,-m+a),
 \qquad b>0,\quad a>b+2|m|.
\]
Set $B_0=b^2$, $M=m^2$, $z=a^2-b^2-4m^2$. Then $z>0$, and direct expansion
using \eqref{four:eq:moments} gives the exact identity
\begin{align}
 9E_{23}={}&4z^3+(45B_0+51M+29)z^2\notag\\
 &+(72B_0^2+120B_0M+144M^2+56B_0+48M)z\notag\\
 &+32B_0^3+144B_0^2M+144B_0M^2+32B_0^2+240B_0M.
 \label{four:eq:certificate}
\end{align}
Every term is nonnegative and $4z^3>0$, so $E_{23}>0$.
On the other hand, $p_2'>0$, $p_3'<0$, and $L_2,L_3\le0$. Consequently,
\[
 p_3'L_3-p_2'L_2\ge0,
 \qquad (\lambda_2-\lambda_3)^3E_{23}<0,
\]
contradicting \eqref{four:eq:difference}. This excludes a simple upper limiting spectrum.

For completeness, the other extreme admits a separate positive polynomial.
Put $A_0=a^2$, $B_0=b^2$, $M=m^2$, and $z=A_0-B_0-4M>0$. Expansion gives
\[
 9E_{14}=P_0(A_0,B_0,M)+P_1(A_0,B_0,M),
\]
where
\begin{align*}
 P_0={}&A_0^3-6A_0^2B_0+33A_0B_0^2+4B_0^3
  +M(99A_0^2-246A_0B_0+3B_0^2)\\
 &+M^2(456A_0-72B_0)-16M^3,\\
 P_1={}&5z^2+(8B_0+240M)z+32B_0^2+48B_0M+1152M^2>0.
\end{align*}
Here $P_1$ is the contribution of ambient curvature $-1$.
To prove $P_0>0$, set $v=B_0/A_0\in[0,1)$ and $u=M/A_0$. The ordering gives
\[
 0\le u\le\frac{(1-\sqrt v)^2}{4}
       \le\frac{(1-v)^2}{4},\qquad u\le\frac14.
\]
Then
\[
 \frac{P_0}{A_0^3}
 =1-6v+33v^2+4v^3+(99-246v+3v^2)u
       +(456-72v-16u)u^2.
\]
The first term is $(1-3v)^2+24v^2+4v^3>0$, and the last coefficient
is at least $380$. If the coefficient of $u$ is nonnegative, positivity follows.
Otherwise $v>2/5$ and replacing $u$ by its upper bound gives
\[
 \frac{P_0}{A_0^3}\ge\frac{Q(v)}4,\qquad
 Q(v)=103-468v+726v^2-236v^3+3v^4.
\]
On $[2/5,1]$, $Q''\ge72$, $Q'(2/5)=36/125>0$, and
$Q(2/5)=10583/625>0$. Thus $E_{14}>0$.
At a lower Omori limit, $p_4'>0$, $p_1'<0$, and $L_1,L_4\ge0$, so
\[
 p_4'L_4-p_1'L_1\ge0,
 \qquad (\lambda_1-\lambda_4)^3E_{14}<0,
\]
again contradicting \eqref{four:eq:difference}. This proves the lemma.
\end{proof}

\section{An outside double principal curvature}\label{sec:outside}

\begin{lemma}\label{four:lem:outside}
Assume $S>0$. A limiting spectrum with exactly three distinct principal
curvatures cannot have its double root at either end of the ordered spectrum.
\end{lemma}
\begin{proof}
This step applies to any convergent normalized tensor data, including the
Omori limits above. Suppose the spectrum has exactly three distinct values
\[
 (\alpha,\beta,\beta,\gamma),\qquad
 \alpha=-\beta-d,\quad\gamma=-\beta+d,\quad d>0,
\]
where $\beta$ is outside the interval $[\alpha,\gamma]$.
Reversing the normal if needed, take $\beta>d/2>0$, so $\beta$ is the largest
eigenvalue. The index order in this paragraph is not the ordered eigenvalue order.
The derivatives of the first three power sums give
\[
 h_{11k}=h_{44k}=0,\qquad h_{22k}+h_{33k}=0.
\]
The surviving symmetric third-order components can consequently be grouped as
\begin{align*}
 X&=h_{122}^2+h_{123}^2,&
 Y&=h_{224}^2+h_{234}^2,\\
 Z&=h_{124}^2+h_{134}^2,&
 W&=h_{222}^2+h_{223}^2.
\end{align*}
Here $h_{133}=-h_{122}$, $h_{334}=-h_{224}$,
$h_{233}=-h_{222}$, and $h_{333}=-h_{223}$. Thus $X,Y,Z,W\ge0$.
Directly evaluating \eqref{four:eq:norm}, \eqref{four:eq:cubic}, and \eqref{four:eq:ab} gives
\begin{align}
 6X+6Y+6Z+4W&=S(S+4),\label{four:eq:rep1}\\
 -4\gamma X-4\alpha Y-4\beta Z+8\beta W&=(S+4)f_3,\label{four:eq:rep2}\\
 2\alpha(\alpha-4\beta)X+2\gamma(\gamma-4\beta)Y
 +2(2S-3\beta^2)Z-4\beta^2W&=Sf_4-f_3^2+S^2.\label{four:eq:rep3}
\end{align}
Also $S=4\beta^2+2d^2$ and $f_3=-6\beta d^2$.

If $d/2<\beta\le d$, the four component groups contributing to
$C/|\nabla \mathbf A|^2$ have respective coefficients
\[
 (\beta-d)/3,\quad(\beta+d)/3,\quad-\beta/3,\quad\beta.
\]
Each is at least $-\beta/3$. Consequently
\[
 -\frac{3\beta d^2}{S}=\frac{f_3}{2S}
     =\frac{C}{|\nabla \mathbf A|^2}\ge-\frac\beta3,
\]
which forces $4\beta^2\ge7d^2$, contradicting $\beta\le d$.

If $\beta\ge d$, a linear combination of \eqref{four:eq:rep1}--\eqref{four:eq:rep3}
eliminates $Z,W$ and gives
\begin{equation}
 (\beta+d)X+(\beta-d)Y
 =-\frac{\beta d^2
       (24\beta^2d^2+16\beta^2+3d^4+8d^2)}{4\beta^2-d^2}<0.
 \label{four:eq:repcontradiction}
\end{equation}
For verification, the multipliers of the three equations are respectively
\[
 -\frac{\beta(\beta^2+d^2)}{2(4\beta^2-d^2)},\qquad
 \frac{S}{8(4\beta^2-d^2)},\qquad
 \frac{\beta}{2(4\beta^2-d^2)}.
\]
The left side of \eqref{four:eq:repcontradiction} is nonnegative. This contradiction
proves the lemma.
\end{proof}

\section{The extremal Gauss--Kronecker values}\label{sec:endpoints}
\begin{proposition}\label{four:prop:main}
One has $f_3=0$. If $S>0$, then $K$ is nonconstant, and
\[
 \boxed{\overline{K(M)}=[0,S^2/16].}
\]
Under $S>0$, the proof uses the following intermediate conclusions.
\begin{enumerate}
\item Hessian Omori sequences for either $\sup_M f_4$ or $\inf_M f_4$
cannot have a limiting spectrum with four distinct eigenvalues.
\item Write $p_0(t)=t^4-\frac S2t^2-\frac{f_3}{3}t$.
Its three stationary points $\mu_1<\mu_2<\mu_3$ are distinct, and
\[
 \inf_M K=-p_0(\mu_2).
\]
The limiting spectrum at this endpoint has the form
$\lambda_1<\lambda_2=\lambda_3<\lambda_4$.
In particular,
\[
\boxed{\inf_M(\lambda_3-\lambda_2)=0.}
\]
\item A limiting spectrum with exactly three distinct eigenvalues cannot
have its double eigenvalue at either outside end of the ordered spectrum.
\end{enumerate}
\end{proposition}

\begin{proof}[Proof of Proposition~\ref{four:prop:main}]
If $S=0$, then $\mathbf A=0$ and $f_3=0$ immediately. Assume $S>0$ from now on.
Newton's identity is $f_4=S^2/2-4K$, so $\sup f_4$ corresponds to $\inf K$.
If $K$ were constant, all characteristic coefficients would be constant,
and the hypersurface would be isoparametric. Lemma~\ref{lem:cartan} would give $S=0$.
Thus $K$ is nonconstant.

Since $M$ is connected, the range of a nonconstant $K$ contains an interval.
The quartic $p_0$ therefore has three distinct stationary points
$\mu_1<\mu_2<\mu_3$, and the full algebraic interval on which $p_0+K$
has four real roots, counting multiplicities, is
\[
 [a_0,b_0],\qquad
 a_0=-p_0(\mu_2),\qquad
 b_0=-\max\{p_0(\mu_1),p_0(\mu_3)\},\qquad a_0<b_0.
\]
If $\inf_M K$ were strictly inside this interval, its limiting spectrum
would be simple, contrary to Lemma~\ref{four:lem:simple}. If $\inf_M K=b_0$, then $K\equiv b_0$,
also impossible. Hence $\inf_M K=a_0$. At this lower endpoint there is
exactly one double root, the middle one $\mu_2$. This proves part (2).

Likewise, the lower Omori limit of $f_4$ forces $\sup K$ to be an endpoint
of $[a_0,b_0]$. Nonconstancy excludes $\sup K=a_0$, so $\sup K=b_0$.
At this upper endpoint an outside pair of roots coincides. Lemma~\ref{four:lem:outside} excludes exactly three distinct roots, 
and $a_0<b_0$ excludes a triple root.
The only remaining possibility consists of two double roots,
\[
 (\lambda_1,\lambda_2,\lambda_3,\lambda_4)=(-r,-r,r,r),
 \qquad r=\sqrt{S/4}.
\]
Since $f_3$ is constant, evaluation at this limit gives $f_3=0$.
The algebraic interval is then $[0,S^2/16]$, and both endpoints are the
infimum and supremum of $K$. The characteristic polynomial is even,
so the remaining principal curvatures occur in opposite pairs.
This proves the proposition.
\end{proof}

\section{The two-double-root limit}\label{sec:twodouble}

\begin{lemma}\label{four:lem:double}
Suppose $S>0$ and $f_3=0$. No convergent tensor data through third order
arising as above can have limiting eigenvalues $(a,a,-a,-a)$, $a>0$.
\end{lemma}
\begin{proof}
All components below denote the limiting components.
The first derivatives of the mean curvature and $S$, together with
the second derivatives of $f_3$, give
\begin{equation}\label{four:eq:two-traces}
 h_{11k}+h_{22k}=h_{33k}+h_{44k}=0,\qquad
 \sum_{ij}\epsilon_i h_{ijk}h_{ijl}=0,
 \quad \epsilon=(1,1,-1,-1).
\end{equation}
For the second assertion, the term involving $h_{iikl}$ vanishes
because $\mathbf A^2=a^2I$ and $\sum_i h_{iikl}=0$.
In particular, direct expansion yields
\begin{align*}
 h_{111}^2+h_{112}^2
   &=h_{133}^2+h_{134}^2=h_{233}^2+h_{234}^2,\\
 h_{333}^2+h_{334}^2
   &=h_{113}^2+h_{123}^2=h_{114}^2+h_{124}^2,\\
 0&=h_{133}h_{233}+h_{134}h_{234}.
\end{align*}
If both left-hand sums of squares vanish, then $\nabla h=0$,
contrary to $|\nabla h|^2=S(S+4)>0$.
Interchange the two eigenspaces and reverse the normal if necessary
so that $h_{111}^2+h_{112}^2>0$.
Rotate the first eigenspace to arrange $h_{111}=0$.
The restricted trace-free cubic on its unit circle has the form
$h_{111}\cos3\theta+h_{112}\sin3\theta$.
Next diagonalize $(h_{1\alpha\beta})_{\alpha,\beta=3,4}$,
so that $h_{134}=0$.
The displayed identities give
$|h_{222}|=|h_{133}|=|h_{234}|>0$ and $h_{233}=0$.
Successive reflections of $e_2,e_1,e_3$ make these three nonzero
components positive without changing the signs already fixed.
Thus
\[
 h_{222}=h_{133}=h_{234}=b>0,\qquad h_{233}=0.
\]
Put $r=h_{333}$ and $s=h_{444}$.
The $(1,3),(1,4),(2,3),(2,4)$ equations in
\eqref{four:eq:two-traces} give, respectively,
\[
 -2b(h_{123}+r)=0,\quad 2b(s-h_{124})=0,\quad
 2b(s-h_{113})=0,\quad 2b(r-h_{114})=0.
\]
The complete list of first derivatives, up to symmetry, is therefore
\[
\begin{array}{c|rrrrrrrrrr}
ijk&111&112&122&222&113&123&223&114&124&224\\\hline
h_{ijk}&0&-b&0&b&s&-r&-s&r&s&-r
\end{array}
\]
\[
\begin{array}{c|rrrrrrrrrr}
ijk&133&134&144&233&234&244&333&334&344&444\\\hline
h_{ijk}&b&0&-b&0&b&0&r&-s&-r&s
\end{array}
\]
Put $\sigma=b^2+r^2+s^2$.
The table gives $|\nabla h|^2=16\sigma$ and
\[
 \sum_{ij}h_{ijk}h_{ijl}=4\sigma\delta_{kl}
 \quad\text{if }k,l\text{ belong to the same eigenspace}.
\]
Simons' identity gives $\sigma=a^2(a^2+1)>0$.

We keep the original second-derivative notation.
For $i\le2<j$, the Ricci identity gives
\[
 a(h_{iijj}-h_{jjii})=-2a^2(1+a^2)=-2\sigma.
\]
The first three slots of $h_{ijkl}$ are symmetric.
For index multisets other than these mixed double pairs,
all four slots are symmetric.
The Hessians of the mean curvature and $S$ give
\[
 \sum_i h_{iikl}=0,\qquad
 a\sum_i\epsilon_i h_{iikl}=-\sum_{ij}h_{ijk}h_{ijl}.
\]
Consequently the second derivatives needed below have the following
form, with eight real parameters:
\begin{align*}
 ah_{1111}=ah_{2222}&=u,&ah_{1122}&=-2\sigma-u,\\
 ah_{1112}=-ah_{1222}&=v,\\
 ah_{3333}=ah_{4444}&=w,&ah_{3344}&=2\sigma-w,\\
 ah_{3334}=-ah_{3444}&=z,\\
 ah_{1133}=ah_{2244}&=x-\sigma,&
 ah_{3311}=ah_{4422}&=x+\sigma,\\
 ah_{1144}=ah_{2233}&=-x-\sigma,&
 ah_{4411}=ah_{3322}&=-x+\sigma,\\
 ah_{1134}=-ah_{2234}&=y,&
 ah_{1233}=-ah_{1244}&=\zeta,\qquad ah_{1234}=t.
\end{align*}
These parameters are entries of the original derivatives;
no additional tensor is introduced.

Consider the third derivatives of $f_3=0$.
The term involving $\nabla^3h$ vanishes because
$\mathbf A^2=a^2I$ and $\operatorname{tr}\nabla^3\mathbf A=0$.
The cubic terms in $h_{ijk}$ also vanish.
Indeed, the orthogonal matrix
\[
 \mathcal J=\begin{pmatrix}
 0&1&0&0\\-1&0&0&0\\0&0&0&-1\\0&0&1&0
 \end{pmatrix}
\]
anticommutes with each matrix $(h_{ijk})_{i,j=1}^4$, $k=1,\ldots,4$.
Conjugation by $\mathcal J$ changes the sign of a product of three
such matrices and preserves its trace. Hence
\[
 \sum_{i,j,p}h_{ijk}h_{jpl}h_{pim}=0.
\]
The third derivatives of $f_3$ therefore reduce to
\begin{equation}\label{four:eq:third-direct}
 \sum_{ij}\epsilon_i
 \big(ah_{ijkl}h_{ijm}+ah_{ijkm}h_{ijl}
                         +ah_{ijlm}h_{ijk}\big)=0.
\end{equation}
Substituting the displayed components for
$(k,l,m)=111,112,122,222,333,444,334,344$, respectively,
and dividing by nonzero numerical factors gives
\begin{align*}
 0&=-b(v+x),&0&=b(u+3\sigma-2\zeta-y),\\
 0&=b(-v+x-2t),&0&=b(u+\sigma+y),\\
 0&=s(x+z)+r(\sigma-\zeta-w),\\
 0&=-r(x+z)+s(\sigma-\zeta-w),\\
 0&=2sy-2rt+3s\sigma-rz-sw+rx+s\zeta,\\
 0&=-sx+3r\sigma+r\zeta-rw+sz+2ry+2st.
\end{align*}
Since $b>0$, the first four equations give
\[
 v=-x,\qquad t=x,\qquad
 u=-\sigma-y,\qquad \zeta=\sigma-y.
\]
If $r^2+s^2>0$, the next two equations imply $z=-x$ and $w=y$.
The last two equations then give $4s\sigma=4r\sigma=0$,
which is impossible.

If $r=s=0$, the cases $(k,l,m)=133,234$ of
\eqref{four:eq:third-direct}, with the same substitutions, give
\[
 0=b(y-w),\qquad 0=b(w-y-2\sigma).
\]
Adding them gives $0=-2b\sigma$, again impossible.
This proves the lemma.
All differentiated identities hold before the limiting eigenvalues
are imposed.
\end{proof}

\section{A proof of Theorem~\ref{thm:four}}
\begin{proof}[Proof of Theorem \ref{thm:four}]
If $S>0$, Proposition \ref{four:prop:main} gives $f_3=0$ and a Hessian Omori
sequence for $\inf f_4$ whose eigenvalues converge to two double roots
$(-a,-a,a,a)$, $a=\sqrt{S/4}>0$. Lemma~\ref{lem:bounds} bounds all derivatives through
third order, so the limiting tensor data satisfy every identity used in
Lemma \ref{four:lem:double}. That lemma is a contradiction. Hence $S=0$ and
$\mathbf A=0$. A connected complete totally geodesic immersion into $\HH^5$
has image a full geodesic $\HH^4$; its induced local isometry is a covering,
and $\HH^4$ is simply connected.
\end{proof}


\begin{thebibliography}{99}
\bibitem{Cartan} \'E. Cartan,
``Familles de surfaces isoparam\'etriques dans les espaces \`a courbure constante'',
Ann. Mat. Pura Appl. (4) \textbf{17} (1938), 177--191.

\bibitem{ChenLi25} Y. Chen and T. Li,
``Local rigidity of constant mean curvature hypersurfaces in space forms'',
J. Math. Anal. Appl. \textbf{543}:2 (2025), article 128974.
\href{https://doi.org/10.1016/j.jmaa.2024.128974}{doi:10.1016/j.jmaa.2024.128974}.

\bibitem{CDK} S. S. Chern, M. do Carmo and S. Kobayashi,
``Minimal submanifolds of a sphere with second fundamental form of constant length'',
pp. 59--75 in \emph{Functional Analysis and Related Fields}, edited by
F. E. Browder, Springer, Berlin, 1970.

\bibitem{CLW} Q.-M. Cheng, F. Li and G. Wei,
``Complete minimal hypersurfaces with  constant scalar curvature  in $H^4(-1)$'', preprint, 2026.

\bibitem{CLWY} Q.-M. Cheng, F. Li, G. Wei and J. Yin,
``An improved result on Chern conjecture'', arXiv:2610.05276v2, 2026.


\bibitem{CP} Q.-M. Cheng and Y. Peng,
``Complete minimal hypersurfaces in a hyperbolic space $H^4(-1)$'',
Pacific J. Math. \textbf{338}:2 (2025), 251--265.

\bibitem{CW} Q.-M. Cheng and Q.-R. Wan,
``Complete hypersurfaces of $\mathbb R^4$ with constant mean curvature'',
Monatsh. Math. \textbf{118} (1994), 171--204.

\bibitem{CZ} Q. Cui and B. Zhang,
``Complete minimal hypersurfaces in $\mathbb H^5$ with constant scalar
curvature and zero Gauss--Kronecker curvature'',
Results Math. \textbf{81}:4 (2026), article 105.

\bibitem{Lawson} H. B. Lawson, Jr.,
``Local rigidity theorems for minimal hypersurfaces'',
Ann. of Math. (2) \textbf{89}:1 (1969), 187--197.

\bibitem{Omori} H. Omori,
``Isometric immersions of Riemannian manifolds'',
J. Math. Soc. Japan \textbf{19}:2 (1967), 205--214.

\bibitem{PT1} C.-K. Peng and C.-L. Terng,
``Minimal hypersurfaces of spheres with constant scalar curvature'',
pp. 177--198 in \emph{Seminar on Minimal Submanifolds}, edited by
E. Bombieri, Ann. of Math. Stud. \textbf{103}, Princeton University Press,
Princeton, NJ, 1983.

\bibitem{PT2} C.-K. Peng and C.-L. Terng,
``The scalar curvature of minimal hypersurfaces in spheres'',
Math. Ann. \textbf{266}:1 (1983), 105--113.

\bibitem{Simons} J. Simons,
``Minimal varieties in Riemannian manifolds'',
Ann. of Math. (2) \textbf{88}:1 (1968), 62--105.


\bibitem{YC91}
H.~C.~Yang and Q.-M.~Cheng,
\emph{A note on the pinching constant of minimal hypersurfaces with 
constant scalar curvature in the unit sphere},
Chinese Sci. Bull. \textbf{36} (1991), 1--6.

\bibitem{YC94} H. C. Yang and Q.-M. Cheng,
``An estimate of the pinching constant of minimal hypersurfaces with
constant scalar curvature in the unit sphere'',
Manuscripta Math. \textbf{84} (1994), 89--100.

\bibitem{YC98} H. C. Yang and Q.-M. Cheng,
``Chern's conjecture on minimal hypersurfaces'',
Math. Z. \textbf{227}:3 (1998), 377--390.

\bibitem{Yau} S.-T. Yau,
``Harmonic functions on complete Riemannian manifolds'',
Comm. Pure Appl. Math. \textbf{28}:2 (1975), 201--228.

\bibitem{CWY25} Q.-M. Cheng, G. Wei and T. Yamashiro,
``The second gap of the scalar curvature of complete minimal hypersurfaces'',
Comm. Anal. Geom. \textbf{33}:3 (2025), 623--636.

\end{thebibliography}
\end{document}